\documentclass[11pt,reqno]{amsart}
\usepackage{amssymb}

\newtheorem{innercustomgeneric}{\customgenericname}
\providecommand{\customgenericname}{}
\newcommand{\newcustomtheorem}[2]{%
  \newenvironment{#1}[1]
  {%
   \renewcommand\customgenericname{#2}%
   \renewcommand\theinnercustomgeneric{##1}%
   \innercustomgeneric
  }
  {\endinnercustomgeneric}
}

\newcustomtheorem{customthm}{Theorem}
\newcustomtheorem{customlemma}{Lemma}

\newtheorem{theorem}{Theorem}
\newtheorem{lemma}{Lemma}
\newtheorem{example}{Example}
\newtheorem{corollary}{Corollary}
\newtheorem{definition}{Definition}

\newtheorem{remark}{Remark}

\title{$\ell^p$-approach to the entropy of free semigroup actions}

\author{Bing Yu}
\address{Department of Mathematics, Yanbian University, Jilin, China.}
\email{17643391070@163.com}

\author{Meihua Dong}
\address{Department of Mathematics, Yanbian University, Jilin, China.}
\email{sxdmh@ybu.edu.cn}

\author{C.A. Morales}
\address{Hangzhou International Innovation Institute of Beihang University, 311115, Hangzhou, China.}
\email{tchivatze@gmail.com}



\begin{document}
\maketitle

\begin{abstract}
The topological complexity of a free semigroup action depends on
how one aggregates the complexity observed along different words.
Replacing the arithmetic mean of wordwise separated-set counts in
Bufetov's definition~\cite{Bufetov1999} with power means gives a
family of \(\ell^p\)-topological entropies for \(0<p\leq\infty\)
that recovers Bufetov's entropy as \(p\to1\) and distinguishes
actions with equal Bufetov entropy. We characterize these entropies
as critical exponential rescaling rates for membership in \(\ell^p\),
prove the equivalence of the separated-set, spanning-set, and
open-cover formulas, and show that they vanish under
\(\ell^r\)-mean equicontinuity. For \(1\leq p\leq\infty\), we give
a spectral formula using weighted shifts on the space of word
sequences. For every \(p\), we establish a variational principle
over measures on the phase space that admit invariant skew-product
lifts. At positive integer exponents, diagonal Cartesian powers
extend Bufetov's skew-product formula and yield a limiting formula
at \(p=\infty\). For Ruelle-expanding generators on compact connected
metric spaces, we compute the entropy from generator degrees and
periodic-point growth and, for finite \(p\), from the spectral
radius of a weighted transfer operator.
\end{abstract}

\section{Introduction}

\noindent
Let $X$ be a compact metric space, and let
\(\varphi_0,\ldots,\varphi_{m-1}\colon X\to X\) be continuous maps.
These maps define an action \(\varphi\) of the free semigroup on
\(m\) generators $F^+_m$. For a word \(w=w_0\cdots w_{n-1}\in F^+_m\), we use the
convention
\[
\varphi_w=\varphi_{w_{n-1}}\circ\cdots\circ\varphi_{w_0}.
\]
We write \(u\preceq w\) if \(u\) is a prefix of \(w\), that is,
if \(w=uv\) for some possibly empty word \(v\). We include the
empty prefix \(\varnothing\), with
\(\varphi_{\varnothing}=\mathrm{id}_X\).

Two topological entropies are often associated to such actions
both supported on the Bowen metric
\[
d_w(x,y)=\max_{u\preceq w}
d\bigl(\varphi_u(x),\varphi_u(y)\bigr).
\]
Let \(B(w,\varepsilon)\) denote the maximal cardinality of a subset
of \(X\) whose distinct points have \(d_w\)-distance greater than
\(\varepsilon\). Bufetov \cite{Bufetov1999} defined the topological
entropy of the action by
\[
h_{\mathrm{Buf}}(\varphi)
=
\lim_{\varepsilon\to0}\limsup_{n\to\infty}
\frac1n\log\!\left(
\frac1{m^n}\sum_{|w|=n}B(w,\varepsilon)
\right).
\]
For one generator, this reduces to the classical topological
entropy of the generating map.

On the other hand, Bi\'s~\cite{Bis2004} uses a single metric
\(D_n=\max_{|w|=n}d_w\) to measure separation by all words of
length at most \(n\). 
More precisely,
\[
h_{\mathrm{Bi\acute{s}}}(\varphi)
=
\lim_{\varepsilon\to0}\limsup_{n\to\infty}
\frac{1}{n}\log B_{\mathrm{Bi\acute{s}}}(n,\varepsilon),
\]
where \(B_{\mathrm{Bi\acute{s}}}(n,\varepsilon)\) denotes the
maximal cardinality of an \(\varepsilon\)-separated set for the metric $D_n$.
Bi\'s's entropy bounds Bufetov's from
above.

Our starting point is the arithmetic mean of the wordwise
counts in Bufetov's definition. The following theorem shows
that the growth rates obtained from power means of order \(p\)
converge to Bufetov's entropy as \(p\to1\), even when the limit
in \(p\) is taken after the limits in word length and separation
scale.

\begin{customthm}{A}
\label{abuela}
Every action \(\varphi\) of a finitely generated free semigroup
by continuous self-maps of a nonempty compact metric space satisfies
\[
h_{\mathrm{Buf}}(\varphi)
=
\lim_{p\to1}\lim_{\varepsilon\to0}\limsup_{n\to\infty}
\frac1n\log\!\left[
\left(\frac1{m^n}\sum_{|w|=n}B(w,\varepsilon)^p\right)^{1/p}
\right].
\]
\end{customthm}

Motivated by this result, we retain the exponent \(p\) as a
parameter.

\begin{definition}[Separated-set \(\ell^p\)-topological entropy]
For \(0<p\leq\infty\), the \emph{separated-set
\(\ell^p\)-topological entropy} of \(\varphi\) is
\[
h_{\mathrm{sep}}^p(\varphi)
=
\begin{cases}
\displaystyle
\lim_{\varepsilon\to0}\limsup_{n\to\infty}
\frac1n\log\!\left[
\left(\frac1{m^n}\sum_{|w|=n}B(w,\varepsilon)^p\right)^{1/p}
\right],
& 0<p<\infty,\\[2ex]
\displaystyle
\lim_{\varepsilon\to0}\limsup_{n\to\infty}
\frac1n\log\!\left(\max_{|w|=n}B(w,\varepsilon)\right),
& p=\infty.
\end{cases}
\]
\end{definition}

Yu and Dong~\cite{YuDong2025} introduced square-averaged
topological entropy for free semigroup actions. For the same
generator list, their invariant is the \(p=2\) member of our
family. The equivalence of the separated-set, spanning-set,
and open-cover formulas, together with metric independence,
factor monotonicity, and conjugacy invariance, also overlaps
at this exponent. Here we study how the entropy varies with
\(p\), and show that changing the exponent can distinguish
actions with equal Bufetov entropy. We give a sequence-space
characterization, a diagonal skew-product formula at positive
integer exponents, and a spectral representation by weighted
shifts. Our variational principle below uses metric entropies defined
through invariant skew-product lifts of measures on \(X\).
Yu and Dong use quadratic means of Shannon entropies of joined
partitions for measures preserved by every generator.

The parameter \(p\) controls how strongly words with large
separated-set counts contribute to the entropy. At \(p=1\) we
recover Bufetov's entropy. At \(p=\infty\) we retain the largest
count at each word length, which is bounded by the corresponding
separated-set count for Bi\'s's metric.
We prove that the
separated-set, spanning-set, and open-cover formulas agree for
every \(0<p\leq\infty\), extending the open-cover characterization
at \(p=1\) of Tang et al \cite[Theorem~2.4]{TangLiCheng2017}.
We denote their common value by \(h_{\mathrm{top}}^p(\varphi)\) and call it {\em $\ell^p$-topological entropy} of $\varphi$.
We also give two actions with the same Bufetov entropy whose
\(\ell^p\)-topological entropies differ for every \(p\ne1\).
By conjugacy invariance, these differences rule out a
topological conjugacy between the actions.

The following two results will justify the terminology in the above definition. The first one assigns a suitable $\ell^p$ space to the $\ell^p$ topological entropy. Given \(0<p<\infty\) write
\[
\ell^p(F_m^+)
=
\left\{
a=(a_w)_{w\in F_m^+}\in\mathbb C^{F_m^+}:
\sum_{w\in F_m^+}|a_w|^p<\infty
\right\},
\qquad 0<p<\infty,
\]
where \(|a_w|\) denotes the complex modulus.
For \(p=\infty\), we define \(\ell^\infty(F_m^+)\) as the set of
the bounded sequences indexed by \(F_m^+\).
To any map
\[
a\colon\mathbb R\times(0,\infty)\longrightarrow
\mathbb C^{F_m^+},
\]
we define its \emph{\(\ell^p\)-membership entropy} by
\[
\Gamma_p(a)
=
\sup_{\varepsilon>0}
\inf\bigl\{s\in\mathbb R:
a(s,\varepsilon)\in\ell^p(F_m^+)\bigr\},
\qquad 0<p\leq\infty,
\]
with \(\inf\varnothing=+\infty\). The $\ell^p$-membership entropy measures how much rescaling is needed
to make the map $a$ \(p\)-summable, or bounded when
\(p=\infty\). At each scale \(\varepsilon\), the inner infimum
records the least admissible rate in the sense of an infimum.
The supremum over \(\varepsilon\) records the most demanding
scale. For the exponentially rescaled word counts below,
\(\Gamma_p\) is therefore the rate above which membership holds
at every scale and below which it fails at some scale.

To any free semigroup action \(\varphi\) we can assign a map
$a^{(p)}_\varphi\colon\mathbb R\times(0,\infty)\longrightarrow
\mathbb C^{F_m^+}$ by rescaling the separated-set counts:
\[
\bigl(a_\varphi^{(p)}(s,\varepsilon)\bigr)_w
=
e^{-s|w|}m^{-|w|/p}B(w,\varepsilon),
\qquad w\in F_m^+,
\]
with \(1/\infty=0\). The factor \(m^{-|w|/p}\) normalizes the
counts at each word length, and the exponential factor ensures
that membership in \(\ell^p(F_m^+)\) persists as \(s\) increases.

\begin{customthm}{B}
\label{flauta}
For every free semigroup action on a compact metric space \(\varphi\) one has
\[
h_{\mathrm{top}}^p(\varphi)
=
\Gamma_p\bigl(a_\varphi^{(p)}\bigr).
\]
\end{customthm}

At \(p=1\), Theorem~\ref{flauta} rewrites Bufetov's entropy
as a critical summability rate for the wordwise separated-set
counts. A related convergence appears
Carvalho et al
\cite{CarvalhoRodriguesVarandas2017}, who recover the entropy
of Ruelle-expanding actions from the radius of convergence of
a dynamical zeta function built from periodic-point counts.
The sequence-space formula here applies to arbitrary
continuous generators on compact metric spaces and includes
the boundedness criterion at \(p=\infty\).

Next, we express the $\ell^p$ topological entropy as the spectral radii of suitable operators in $\ell^p(F^+_m)$.
For a finite open cover \(\mathcal A\)
of \(X\) and a word \(w\), set
\[
\mathcal A_w=\bigvee_{u\preceq w}\varphi_u^{-1}\mathcal A,
\]
where the join runs over all prefixes of \(w\), including the
empty prefix. Let \(C_\mathcal{A}(w)=N(\mathcal A_w)\) be the minimum cardinality
of a subcover of \(\mathcal A_w\).
For \(1\leq p\leq\infty\),
define the map \(T_{\mathcal A,p}:\ell^p(F^+_m)\to \ell^p(F^+_m)\) by
\[
(T_{\mathcal A,p}a)_{iw}
=
m^{-1/p}\frac{C_{\mathcal A}(iw)}{C_{\mathcal A}(w)}\,a_w,
\qquad i\in\{0,\ldots,m-1\},\quad w\in F_m^+
\]
with \((T_{\mathcal A,p}a)_i=0\) for words of length one.
Here \(1/\infty=0\). This is a weighted shift
on a directed tree \cite{JablonskiJungStochel2012}.

\begin{customthm}{C}[Spectral-radius formula]
\label{thm:weighted-shift}
Let \(\varphi\) be a free semigroup action generated by \(m\)
continuous self-maps of a nonempty compact metric space \(X\).
For every finite open cover \(\mathcal A\) of \(X\) and every
\(1\leq p\leq\infty\), the shift \(T_{\mathcal A,p}\) defined
above is bounded on \(\ell^p(F_m^+)\). Moreover,
\[
h_{\mathrm{top}}^p(\varphi)
=
\sup_{\mathcal A}\log r(T_{\mathcal A,p}),
\]
where the supremum ranges over all finite open covers of \(X\)
and \(r(T_{\mathcal A,p})\) is the spectral radius.
\end{customthm}

We next consider actions generated by Ruelle-expanding maps.
Carvalho, Rodrigues, and Varandas~\cite{CarvalhoRodriguesVarandas2017}
related Bufetov's entropy for these actions to the exponential
growth of the average number of periodic points. We recall the
definition before stating the formula for general \(p\).

\begin{definition}[Ruelle-expanding map]
A continuous map \(T\colon X\to X\) on a compact metric space
\((X,d)\) is \emph{Ruelle-expanding} if there exist \(c>0\),
\(\rho>0\), and \(0<\lambda<1\) with the following properties.
\begin{enumerate}
\item Distinct preimages of the same point are uniformly
separated. In other words, if \(x\ne y\) and \(T(x)=T(y)\),
then \(d(x,y)>c\).
\item For every \(x\in X\) and every \(a\in T^{-1}(x)\),
there is an inverse branch \(g\colon B_d(x,\rho)\to X\)
such that
\[
g(x)=a,\qquad T\circ g=\mathrm{id}_{B_d(x,\rho)},
\qquad d(g(y),g(z))\leq\lambda\,d(y,z)
\]
for all \(y,z\in B_d(x,\rho)\).
\end{enumerate}
\end{definition}

On a nonempty compact connected metric space, a Ruelle-expanding
map has the same finite number of preimages at every point.
We call this number its degree denoted by $\mathrm{deg}(T)$. 

Theorem~A of Carvalho, Rodrigues, and
Varandas~\cite{CarvalhoRodriguesVarandas2017} identifies Bufetov's
entropy with the exponential growth rate of the arithmetic mean
of the wordwise fixed-point counts. The following result extends
both the periodic-point formula and the spectral-radius formula
to \(\ell^p\)-topological entropy.

\begin{customthm}{D}[Periodic points and transfer operators]
\label{kefir}
Let \(\varphi\) be generated by Ruelle-expanding maps
\(\varphi_0,\ldots,\varphi_{m-1}\) on a compact
connected metric space \(X\). For \(0<p\leq\infty\),
\[
h_{\mathrm{top}}^p(\varphi)
=
\begin{cases}
\displaystyle
\lim_{n\to\infty}\frac1n\log\!\left[
\left(
\frac1{m^n}\sum_{|w|=n}
\bigl(\#\operatorname{Fix}(\varphi_w)\bigr)^p
\right)^{1/p}
\right],
& 0<p<\infty,\\[2ex]
\displaystyle
\lim_{n\to\infty}\frac1n\log\!\left(
\max_{|w|=n}\#\operatorname{Fix}(\varphi_w)
\right),
& p=\infty.
\end{cases}
\]
For \(0<p<\infty\), write \(d_i=\deg(\varphi_i)\) and define
\(\mathcal L_p\colon C(X)\to C(X)\) by
\[
(\mathcal L_p f)(x)
=
\frac1m\sum_{i=0}^{m-1}d_i^{p-1}
\sum_{\varphi_i(y)=x}f(y).
\]
Then
\[
h_{\mathrm{top}}^p(\varphi)=\frac1p\log r(\mathcal L_p),
\]
where \(r(\mathcal L_p)\) is the spectral radius of \(\mathcal L_p\).
\end{customthm}

Afterwards, we consider a condition that forces the whole entropy
family to vanish. For a single transformation, mean
equicontinuity controls the long-run average distance between
orbits of nearby points~\cite{LiTuYe2015}. For a semigroup action,
we take a power mean of the distances over the prefixes of each
word and require the estimate to hold uniformly over sufficiently
long words. The exponent \(r\) governs the mean of orbit distances,
and \(p\) governs the mean of separated-set counts.

Let \(0<r<\infty\). For a word \(w\) of length \(n\), set
\[
d_{w,r}(x,y)
=
\left(
\frac{1}{n+1}\sum_{u\preceq w}
d\bigl(\varphi_u(x),\varphi_u(y)\bigr)^r
\right)^{1/r}.
\]

\begin{definition}[\(\ell^r\)-mean equicontinuity]
The action \(\varphi\) is
\emph{\(\ell^r\)-mean equicontinuous} if for every \(\epsilon>0\)
there exist \(\delta>0\) and \(N\in\mathbb N\) such that
\[
d(x,y)<\delta
\quad\Longrightarrow\quad
d_{w,r}(x,y)<\epsilon
\]
for all \(x,y\in X\) and every word \(w\) with \(|w|\geq N\).
\end{definition}

For a one-generator action generated by \(T\), the prefixes of
the unique word of length \(n\) act by
\(\mathrm{id}_X,T,\ldots,T^n\). At \(r=1\), the prefix mean is
therefore the ordinary Ces\`aro average of the orbit distances.
The equivalence established by Qiu and Zhao~\cite{QiuZhao}
relates our uniform finite-time condition to the classical
limsup condition.

\begin{example}[The one-generator case]
\label{zarro}
Let \(T\colon X\to X\) be continuous on a nonempty compact
metric space, and let \(\varphi\) be the one-generator action
generated by \(T\). Then \(\varphi\) is \(\ell^1\)-mean
equicontinuous if and only if \(T\) is mean equicontinuous
in the sense of \cite{LiTuYe2015}.
\end{example}

Uniform control of the prefix means yields a subexponential
bound on the separated-set counts that holds for every word.
Consequently, the largest count at each word length has zero
exponential growth rate.

\begin{customthm}{E}
\label{madre}
If \(\varphi\) is \(\ell^r\)-mean equicontinuous for some
\(0<r<\infty\), then
\[
h_{\mathrm{top}}^p(\varphi)=0
\qquad\text{for every }0<p\leq\infty.
\]
\end{customthm}

By Example~\ref{zarro}, the one-generator case of
Theorem~\ref{madre} recovers the classical vanishing result.

\begin{corollary}[\cite{LiTuYe2015}]
Every mean equicontinuous continuous map \(T\) of a nonempty
compact metric space has zero topological entropy.
\end{corollary}

\begin{proof}
Let \(\varphi\) be the one-generator action generated by \(T\).
Since \(T\) is mean equicontinuous, Example~\ref{zarro} shows
that \(\varphi\) is \(\ell^1\)-mean equicontinuous. Theorem \ref{madre} therefore gives \(h_{\mathrm{top}}^1(\varphi)=0\).
For a one-generator action, \(h_{\mathrm{top}}^1(\varphi)\)
equals the ordinary topological entropy of \(T\). Hence
\(h_{\mathrm{top}}(T)=0\).
\end{proof}

To finish we present a variational principle for the $\ell^p$ topological entropy.
Let \(F=F_1\) be the skew product on \(\Sigma_m^+\times X\),
and let \(\pi\) and \(\pi_X\) be the projections onto
\(\Sigma_m^+\) and \(X\), respectively. For a Borel probability
measure \(\nu\) on \(X\), let
\[
\mathcal L(\nu)
=
\bigl\{\mu\in\mathcal M_F:(\pi_X)_*\mu=\nu\bigr\},
\]
where \(\mathcal M_F\) denotes the set of \(F\)-invariant Borel
probability measures. We call \(\nu\) \emph{admissible} if
\(\mathcal L(\nu)\ne\varnothing\).

For \(0<p\leq\infty\) and admissible \(\nu\), define the
\emph{\(\ell^p\)-metric entropy} of \(\varphi\) with respect
to \(\nu\) by
\[
h_\nu^p(\varphi)
=
\sup_{\mu\in\mathcal L(\nu)}
\left\{
h_\mu(F\mid\pi)
-\frac{\log m-h_{\pi_*\mu}(\sigma)}{p}
\right\},
\qquad \frac1\infty=0,
\]
where \(h_\mu(F\mid\pi)=h_\mu(F)-h_{\pi_*\mu}(\sigma)\)
is the relative metric entropy over the base.

At \(p=1\), the expression in braces is \(h_\mu(F)-\log m\).
Thus \(h_\nu^1(\varphi)\) agrees with the lift-based entropy
\(h_\nu^{(2)}\) of Carvalho et al \cite[Definition~7.5]{CarvalhoRodriguesVarandas2018}
for the uniform Bernoulli reference walk. The exponent \(p\)
changes the weight of the base-entropy correction.

\begin{customthm}{F}
\label{thm:lp-variational}
Let \(\varphi\) be an action of the free semigroup \(F_m^+\)
by continuous self-maps of a nonempty compact metric space \(X\).
For every \(0<p\leq\infty\),
\[
h_{\mathrm{top}}^p(\varphi)
=
\sup_{\substack{\nu\in\mathcal P(X)\\
                 \mathcal L(\nu)\ne\varnothing}}
h_\nu^p(\varphi),
\]
where \(\mathcal P(X)\) is the set of Borel probability measures
on \(X\).
\end{customthm}

Finally, Bufetov's main result in \cite{Bufetov1999} is a topological Abramov--Rokhlin formula identifying the
entropy of the skew product over the full \(m\)-shift as
\(\log m+h_{\mathrm{Buf}}(\varphi)\)~\cite{Bufetov1999}.
For an integer exponent \(k\geq1\), we replace the fiber \(X\)
by \(X^k\) and apply the same generator to all coordinates.
Let \(\Sigma_m^+=\{0,\ldots,m-1\}^{\mathbb N_0}\) with the
product topology, and let \(\sigma\) be its left shift. Define
\[
F_k\colon\Sigma_m^+\times X^k\longrightarrow\Sigma_m^+\times X^k,
\quad
F_k(\omega,x_1,\ldots,x_k)
=
\bigl(\sigma\omega,\varphi_{\omega_0}(x_1),\ldots,
                    \varphi_{\omega_0}(x_k)\bigr).
\]

\begin{customthm}{G}[Skew-product formula]
\label{star}
For every integer \(k\geq1\),
\[
h_{\mathrm{top}}(F_k)=\log m+k\,h_{\mathrm{top}}^k(\varphi).
\]
In particular,
\begin{equation}
\label{palus}
h_{\mathrm{top}}^\infty(\varphi)
=
\lim_{k\to\infty}
\frac{h_{\mathrm{top}}(F_k)-\log m}{k}.
\end{equation}
\end{customthm}

The remainder of the paper is organized as follows: Section~\ref{sec2} develops the preliminary properties of
\(\ell^p\)-topological entropy and establishes the equivalence of
the separated-set, spanning-set, and open-cover formulations.
Section~\ref{sec3} contains the proofs of the main theorems.
Section~\ref{sec4} gives explicit computations and examples
comparing \(\ell^p\)-topological entropy with the entropies of
Bufetov and Bi\'s.

\section{Preliminaries}
\label{sec2}

\noindent
We first record a comparison of power means on finite uniform
probability spaces. We then introduce the open-cover and spanning-set
formulations and collect the properties used in the proofs of the main
theorems.

To simplify, for a family \(a=(a_w)_{|w|=n}\) of nonnegative numbers, write
\[
M_{p,n}(a)=
\begin{cases}
\displaystyle
\left(\frac{1}{m^n}\sum_{|w|=n}a_w^p\right)^{1/p},
& 0<p<\infty,\\[1ex]
\displaystyle\max_{|w|=n}a_w,
& p=\infty.
\end{cases}
\]
For nonnegative entries \(a_w\) and
\(r\geq1\) finite, Jensen's inequality \cite[\S~3.5]{Folland1999} gives
\begin{equation}
\label{crime}
M_{1,n}(a)\leq M_{r,n}(a).
\end{equation}

One more property is given below.

\begin{lemma}[Comparison of power means]
\label{pela}
Let \(a=(a_w)_{|w|=n}\) be a family of nonnegative numbers
indexed by the \(m^n\) words of length \(n\). For
\(0<s<\infty\), set
\[
M_{s,n}(a)=
\left(\frac{1}{m^n}\sum_{|w|=n}a_w^s\right)^{1/s},
\qquad
M_{\infty,n}(a)=\max_{|w|=n}a_w.
\]
Then for \(0<p\leq q\leq\infty\), with \(1/\infty=0\),
\begin{equation}
\label{callos}
M_{p,n}(a)
\leq M_{q,n}(a)
\leq m^{n(1/p-1/q)}M_{p,n}(a).
\end{equation}
\end{lemma}

\begin{proof}
First let \(0<p\leq q<\infty\). Set \(r=q/p\geq1\) and
\(b_w=a_w^p\). Then,
\begin{multline*}
M_{r,n}(b)\overset{\eqref{crime}}{\leq} M_{1,n}(b)
=
m^{-n/r}\left(\sum_{|w|=n}b_w^r\right)^{1/r}
\leq\\
m^{-n/r}\sum_{|w|=n}b_w
=
m^{n(1-1/r)}M_{1,n}(b).
\end{multline*}
Since \(b_w=a_w^p\), its arithmetic mean is
\[
M_{1,n}(b)
=
\frac{1}{m^n}\sum_{|w|=n}a_w^p
=
M_{p,n}(a)^p.
\]
Also, \(r=q/p\) gives \(pr=q\) and \(1/r=p/q\). Hence
\[
\begin{aligned}
M_{r,n}(b)
&=\left(\frac{1}{m^n}\sum_{|w|=n}(a_w^p)^r\right)^{1/r}\\
&=\left(\frac{1}{m^n}\sum_{|w|=n}a_w^q\right)^{p/q}
=M_{q,n}(a)^p.
\end{aligned}
\]
Substituting these identities into the comparison for \(b\) gives
\[
M_{p,n}(a)^p
\leq M_{q,n}(a)^p
\leq m^{n(1-p/q)}M_{p,n}(a)^p.
\]
Since \(p>0\), taking \(p\)-th roots preserves both inequalities.
The exponent in the upper bound becomes
\((1-p/q)/p=1/p-1/q\) yielding \eqref{callos} for finite exponents.

Next, fix \(0<p<\infty\) and set
\(a_{\max}=\max_{|w|=n}a_w\). For every finite \(q\geq p\),
the sum defining \(M_{q,n}(a)^q\) contains a term equal to
\(a_{\max}^q\), and each of its \(m^n\) terms is at most
\(a_{\max}^q\). Thus
\[
m^{-n/q}a_{\max}
\leq M_{q,n}(a)
\leq a_{\max}.
\]
Since \(n\) is fixed, \(m^{-n/q}\to1\) as \(q\to\infty\).
The squeeze theorem therefore gives
\[
\lim_{q\to\infty}M_{q,n}(a)=a_{\max}=M_{\infty,n}(a).
\]

Then, letting \(q\to\infty\) in \eqref{callos} (previously proved for finite exponents)
and using \(m^{n(1/p-1/q)}\to m^{n/p}\), we obtain
\[
M_{p,n}(a)
\leq M_{\infty,n}(a)
\leq m^{n/p}M_{p,n}(a).
\]
When \(p=q=\infty\), the factor \(m^{n(1/p-1/q)}\) equals \(1\),
so both inequalities are equalities. Therefore, \eqref{callos} holds in all cases. This completes the proof.
\end{proof}

With this lemma we obtain the following one.

\begin{lemma}
\label{pelus}
For \(0<p\leq q\leq\infty\), with \(1/\infty=0\), one has
\[
h_{\mathrm{sep}}^p(\varphi)
\leq h_{\mathrm{sep}}^q(\varphi)
\leq h_{\mathrm{sep}}^p(\varphi)
   + \left(\frac{1}{p}-\frac{1}{q}\right)\log m.
\]
In particular, if \(h_{\mathrm{sep}}^1(\varphi)<\infty\), then
\(p\mapsto h_{\mathrm{sep}}^p(\varphi)\) is nondecreasing and is
Lipschitz continuous as a function of \(1/p\).
\end{lemma}

\begin{proof}
Fix \(n\geq1\) and \(\varepsilon>0\), and set
\(a_w=B(w,\varepsilon)\) for every word \(w\) of length \(n\).
By Lemma~\ref{pela},
\[
M_{p,n}(a)
\leq M_{q,n}(a)
\leq m^{n(1/p-1/q)}M_{p,n}(a).
\]
Taking logarithms and dividing by \(n\) gives
\[
\frac1n\log M_{p,n}(a)
\leq \frac1n\log M_{q,n}(a)
\leq \frac1n\log M_{p,n}(a)
+\left(\frac1p-\frac1q\right)\log m.
\]
The additive term is independent of \(n\) and \(\varepsilon\).
Taking the limit superior as \(n\to\infty\) and then letting
\(\varepsilon\downarrow0\) yields the stated entropy comparison.

If \(h_{\mathrm{sep}}^1(\varphi)<\infty\),
monotonicity gives finiteness for \(p<1\), and the upper bound
with smaller exponent \(1\) gives finiteness for \(p>1\),
including \(p=\infty\). The comparison then gives
\[
\left|h_{\mathrm{sep}}^p(\varphi)
      -h_{\mathrm{sep}}^q(\varphi)\right|
\leq
\log m\,\left|\frac1p-\frac1q\right|
\qquad (0<p,q\leq\infty).
\]
Thus the entropy is nondecreasing in \(p\) and Lipschitz
continuous in \(1/p\), with Lipschitz constant \(\log m\).
\end{proof}

A sequence indexed by \(F_m^+\) can be
grouped into finite blocks according to word length. For
\(0<p<\infty\), membership in \(\ell^p(F_m^+)\) means that the
sum of the \(p\)-th powers of the absolute entries is finite.
At \(p=\infty\), membership means that the entries are bounded.
The following lemma relates the exponential growth of the
normalized block sizes to the exponential rescaling required
for membership in \(\ell^p(F_m^+)\).

Let \(a=(a_w)_{w\in F_m^+}\) be a family of real or complex
numbers. For \(0<p\leq\infty\), set
\[
A_p(n)=
\begin{cases}
\displaystyle
\left(\frac{1}{m^n}\sum_{|w|=n}|a_w|^p\right)^{1/p},
& 0<p<\infty,\\[1ex]
\displaystyle \max_{|w|=n}|a_w|,
& p=\infty.
\end{cases}
\]
For \(s\in\mathbb R\), define $a^{(s,p)}=(a^{(s,p)}_w)_{w\in F^+_m}$ by
\[
a_w^{(p,s)}=e^{-s|w|}m^{-|w|/p}a_w,
\qquad w\in F_m^+,
\]
where \(1/\infty=0\).

\begin{lemma}[Exponential growth and \(\ell^p\) membership]
\label{castratus}
Every collection of complex numbers \(a=(a_w)_{w\in F_m^+}\) satisfies
\[
\limsup_{n\to\infty}\frac1n\log A_p(n)
=
\inf\bigl\{s\in\mathbb R:
a^{(p,s)}\in\ell^p(F_m^+)\bigr\}.
\]
Here \(\log 0=-\infty\) and \(\inf\varnothing=+\infty\).
\end{lemma}

\begin{proof}
For \(0<p<\infty\), grouping the terms by word length gives
\[
\sum_{w\in F_m^+}|a_w^{(p,s)}|^p
=
\sum_{n\geq1}\bigl(e^{-sn}A_p(n)\bigr)^p.
\]
Write
\[
\gamma_p=\limsup_{n\to\infty}\frac1n\log A_p(n).
\]
For \(0<p<\infty\), the \(n\)-th summand of the series is
\(t_n=(e^{-sn}A_p(n))^p\). Taking its \(n\)-th root gives
\[
t_n^{1/n}
=
e^{-sp}A_p(n)^{p/n}
=
\exp\!\left(
p\left[\frac1n\log A_p(n)-s\right]
\right).
\]
Here we use \(\log 0=-\infty\) and \(\exp(-\infty)=0\).
Since the exponential function is increasing and continuous,
it commutes with the limit superior. Thus
\[
\begin{aligned}
\limsup_{n\to\infty}t_n^{1/n}
&=
\exp\!\left(
p\left[\limsup_{n\to\infty}\frac1n\log A_p(n)-s\right]
\right)\\
&=\exp\!\bigl(p(\gamma_p-s)\bigr).
\end{aligned}
\]
Then, the root test therefore gives
convergence for \(s>\gamma_p\) and divergence for \(s<\gamma_p\).
For \(p=\infty\), membership is equivalent to
\[
\sup_{n\geq1}e^{-sn}A_\infty(n)<\infty.
\]
If \(s>\gamma_\infty\), choose \(t\) with
\(\gamma_\infty<t<s\). For all sufficiently large \(n\),
\(A_\infty(n)\leq e^{tn}\), so the supremum is finite.
If \(s<\gamma_\infty\), choose \(t\) with
\(s<t<\gamma_\infty\). For infinitely many \(n\),
\(A_\infty(n)\geq e^{tn}\), so the supremum is infinite.

In both cases, \(\gamma_p\) is the infimum of the rates that
give membership.
\end{proof}

\begin{remark}
For \(0<p<\infty\), the critical rate in
Lemma~\ref{castratus} admits a tail-sum formulation.
Writing
\[
\gamma_p=\limsup_{n\to\infty}\frac1n\log A_p(n),
\]
we have
\[
\gamma_p
=
\inf\left\{s\in\mathbb R:
\lim_{N\to\infty}
\sum_{\substack{w\in F_m^+\\ |w|\geq N}}
\frac{|a_w|^p}{m^{|w|}}
\bigl(e^{-|w|}\bigr)^{ps}
=0\right\}.
\]
The tail sum is infinite for \(s<\gamma_p\) and tends to zero
as \(N\to\infty\) for \(s>\gamma_p\). This transition is
analogous to the critical-exponent characterization of
Hausdorff dimension. The quantity \(e^{-|w|}\) serves as the
scale of a word, and increasing \(N\) restricts the sum to
smaller scales. The word blocks are fixed, whereas Hausdorff
measure takes an infimum over covers at each scale.
\end{remark}

Tang et al \cite[Theorem~2.4]{TangLiCheng2017}
established the open-cover characterization of Bufetov's
topological entropy. We extend this characterization to
\(\ell^p\)-topological entropy by replacing the arithmetic mean
of the wordwise subcover cardinalities with the normalized power
mean of order \(p\), including the maximum when \(p=\infty\).

\begin{definition}
Let \(\varphi\) be an action of the free semigroup on \(m\)
generators by continuous maps of a compact
Hausdorff space \(X\). The open-cover
\(\ell^p\)-topological entropy is
\[
h_{\mathrm{cov}}^p(\varphi)
=
\sup_{\mathcal A}\limsup_{n\to\infty}
\frac1n\log M_{p,n}\bigl((N(\mathcal A_w))_{|w|=n}\bigr),
\]
where the supremum ranges over all finite open covers of \(X\).
\end{definition}

\begin{definition}[Spanning-set \(\ell^p\)-topological entropy]
Let \(\varphi\) be an action of the free semigroup on \(m\)
generators by continuous self-maps of a compact metric
space \((X,d)\). Given a word \(w\) and \(\varepsilon>0\), a finite
set \(F\subseteq X\) is \emph{\((w,\varepsilon)\)-spanning} if
for every \(x\in X\) there exists \(y\in F\) such that
\[
d_w(x,y)\leq\varepsilon,
\qquad
d_w(x,y)=\max_{u\preceq w}d\bigl(\varphi_u(x),\varphi_u(y)\bigr),
\]
where the maximum is taken over all prefixes of \(w\), including
the empty prefix. Let \(R(w,\varepsilon)\) be the minimum
cardinality of a \((w,\varepsilon)\)-spanning set.

For \(0<p\leq\infty\), the \emph{spanning
\(\ell^p\)-topological entropy} of \(\varphi\) is
\[
h_{\mathrm{span}}^p(\varphi)
=
\lim_{\varepsilon\to0}\limsup_{n\to\infty}
\frac{1}{n}\log M_{p,n}\bigl((R(w,\varepsilon))_{|w|=n}\bigr),
\]
where \(M_{p,n}\) is the normalized power mean of order \(p\)
over words of length \(n\), with the maximum used for \(p=\infty\).
\end{definition}

The following lemma records the dynamical properties of the
separated-set entropy and identifies the common value of the
three formulations. Its diagonal-power identity will enter the
proof of the skew-product formula.

\begin{lemma}
\label{arroz}
Let \(\varphi\) be an action of the free semigroup on \(m\) generators
by continuous self-maps of a nonempty compact metric space \(X\).
For every \(0<p\leq\infty\), the following properties hold.
\begin{enumerate}
\item If \(\psi\) is an action of the same free semigroup on a compact
metric space \(Y\) and \(\pi\colon X\to Y\) is a continuous surjection
such that \(\pi\circ\varphi_i=\psi_i\circ\pi\) for each generator \(i\),
then
\[
h_{\mathrm{sep}}^p(\psi)\leq h_{\mathrm{sep}}^p(\varphi).
\]
\item The entropy \(h_{\mathrm{sep}}^p\) is invariant under topological
conjugacy and is independent of the compatible metric on \(X\).
\item If \(m=1\), then \(h_{\mathrm{sep}}^p(\varphi)\) equals the
ordinary topological entropy of the generator.

\item If \(\varphi\) is \(\ell^r\)-mean equicontinuous for some
\(0<r<\infty\), then \(h_{\mathrm{sep}}^p(\varphi)=0\).

\item\label{item:diagonal-power}
For each integer \(k\geq1\), let \(\varphi^{(k)}\) be the diagonal
action on \(X^k\), generated by the maps
\[
\varphi_i^{(k)}(x_1,\ldots,x_k)
=
\bigl(\varphi_i(x_1),\ldots,\varphi_i(x_k)\bigr).
\]
Then
\[
h_{\mathrm{sep}}^p(\varphi^{(k)})
=
k\,h_{\mathrm{sep}}^{kp}(\varphi),
\]
where \(k\infty=\infty\).
\item For every \(0<p\leq\infty\), the open-cover, spanning-set,
and separated-set formulas give the same value:
\[
h_{\mathrm{cov}}^p(\varphi)
=
h_{\mathrm{span}}^p(\varphi)
=
h_{\mathrm{sep}}^p(\varphi).
\]
In what follows we denote by $h^p_{\mathrm{top}}(\varphi)$ the common value above and call it {\em $\ell^p$-topological entropy} of $\varphi$.
\item For every \(0<p\leq\infty\), Bi\'s's topological entropy
bounds the \(\ell^p\)-topological entropy from above:
\[
h_{\mathrm{top}}^p(\varphi)
\leq h_{\mathrm{top}}^\infty(\varphi)
\leq h_{\mathrm{Bi\acute{s}}}(\varphi).
\]
\end{enumerate}
\end{lemma}

\begin{proof}
Write \(B_\varphi(w,\varepsilon)\) and \(B_\psi(w,\varepsilon)\)
for the maximal separated-set cardinalities for the two actions.

\medskip
\noindent\textbf{Proof of Item (1):}
Fix \(\varepsilon>0\). By uniform continuity of \(\pi\), there
exists \(\delta>0\) such that
\[
d_X(x,x')\leq\delta
\quad\Longrightarrow\quad
d_Y(\pi x,\pi x')\leq\varepsilon.
\]
Let \(E\) be a \((w,\varepsilon)\)-separated set in \(Y\), and
choose one preimage in \(X\) of each point of \(E\). For any two
distinct points \(y,y'\in E\), there is a prefix \(u\) of \(w\),
possibly empty, such that
\(d_Y(\psi_u y,\psi_u y')>\varepsilon\).
If \(x,x'\) are their chosen preimages, the intertwining relation
gives
\[
\pi(\varphi_u x)=\psi_u y,
\qquad
\pi(\varphi_u x')=\psi_u y'.
\]
Consequently, \(d_X(\varphi_u x,\varphi_u x')>\delta\).
The chosen preimages form a \((w,\delta)\)-separated set, so
\[
B_\psi(w,\varepsilon)\leq B_\varphi(w,\delta)
\]
for every word \(w\).

For every finite \(p>0\), the functions \(t\mapsto t^p\) and
\(t\mapsto t^{1/p}\) are increasing on \([0,\infty)\).
Thus the normalized power mean over words of length \(n\)
preserves this inequality, as does the maximum for \(p=\infty\).
Taking logarithms, dividing by \(n\), and taking the limit
superior bounds the entropy expression for \(\psi\) at scale
\(\varepsilon\) by \(h_{\mathrm{sep}}^p(\varphi)\).
Letting \(\varepsilon\to0\) proves the assertion.

\medskip
\noindent\textbf{Proof of Item (2):}
Applying Item~(1) to a conjugacy and its inverse gives conjugacy
invariance. Applying it to the identity map in both directions
between two compatible metrics on \(X\) gives metric independence.

\medskip
\noindent\textbf{Proof of Item (3):}
If \(m=1\), there is only one word of each length. Every power
mean and the maximum then equal the separated-set count for the
orbit segment of the single generator. The defining limits give
its ordinary topological entropy.

\medskip
\noindent\textbf{Proof of Item (4):}
This follows from Theorem~\ref{madre}, whose proof in the next
section uses the separated-set counts directly.

\medskip
\noindent\textbf{Proof of Item (5):}
Equip \(X^k\) with the maximum metric. Since each prefix of \(w\)
acts by the same map in every coordinate, the Bowen metric on
\(X^k\) is
\[
d_w^{(k)}(\mathbf{x},\mathbf{y})
=
\max_{1\leq j\leq k}d_w(x_j,y_j).
\]
Let \(B_k(w,\varepsilon)\) denote the separated set count for
\(\varphi^{(k)}\). Then
\[
B_\varphi(w,\varepsilon)^k
\leq B_k(w,\varepsilon)
\leq B_\varphi(w,\varepsilon/2)^k.
\]
For the lower bound, the Cartesian power of a
\((w,\varepsilon)\)-separated set in \(X\) is separated in \(X^k\).
For the upper bound, choose a \((w,\varepsilon/2)\)-separated
set of maximal cardinality in \(X\). The closed \(d_w\)-balls
of radius \(\varepsilon/2\) centered at this set cover \(X\).
Their Cartesian products cover \(X^k\), and each product has
\(d_w^{(k)}\)-diameter at most \(\varepsilon\). Thus each product
contains at most one point of a \((w,\varepsilon)\)-separated set.

For \(0<p<\infty\), the power mean of order \(p\) of the
\(k\)-th powers satisfies
\[
\left(\frac{1}{m^n}\sum_{|w|=n}
       \bigl(B_\varphi(w,\varepsilon)^k\bigr)^p\right)^{1/p}
=
\left[
\left(\frac{1}{m^n}\sum_{|w|=n}
       B_\varphi(w,\varepsilon)^{kp}\right)^{1/(kp)}
\right]^k.
\]
For \(p=\infty\), the maximum commutes with taking the \(k\)-th
power. Apply these identities to the bounds for
\(B_k(w,\varepsilon)\), take logarithms, divide by \(n\), and
take the limit superior as \(n\to\infty\). The resulting lower
and upper bounds use the scales \(\varepsilon\) and
\(\varepsilon/2\), respectively. Both converge to
\(k\,h_{\mathrm{sep}}^{kp}(\varphi)\) as
\(\varepsilon\to0\). Therefore
\[
h_{\mathrm{sep}}^p(\varphi^{(k)})
=
k\,h_{\mathrm{sep}}^{kp}(\varphi),
\]
with \(k\infty=\infty\).

\medskip
\noindent\textbf{Proof of Item (6):}
Fix \(\varepsilon>0\). By compactness, \(X\) admits a finite open
cover \(\mathcal A\) whose members have \(d\)-diameter at most
\(\varepsilon\). If \(x\) and \(y\) lie in the same member of
\(\mathcal A_w\), then for every prefix \(u\preceq w\), the points
\(\varphi_u(x)\) and \(\varphi_u(y)\) lie in the same member of
\(\mathcal A\). Thus \(d_w(x,y)\leq\varepsilon\), and each member
of \(\mathcal A_w\) contains at most one point of a
\((w,\varepsilon)\)-separated set. Consequently,
\[
B(w,\varepsilon)\leq N(\mathcal A_w)
\]
for every word \(w\).

Conversely, fix a finite open cover \(\mathcal A\), let \(\lambda>0\)
be a Lebesgue number for \(\mathcal A\), and choose \(\delta>0\)
such that \(2\delta<\lambda\). Every closed \(d\)-ball of radius
\(\delta\) then lies in some member of \(\mathcal A\).
Let \(F\) be a \((w,\delta)\)-spanning set of minimum cardinality.
For every \(y\in F\) and every prefix \(u\preceq w\), choose
\(A_{u,y}\in\mathcal A\) containing the closed \(d\)-ball of radius
\(\delta\) centered at \(\varphi_u(y)\). The set
\[
\bigcap_{u\preceq w}\varphi_u^{-1}(A_{u,y})
\]
belongs to \(\mathcal A_w\) and contains the closed \(d_w\)-ball
of radius \(\delta\) centered at \(y\). Since these balls cover
\(X\) as \(y\) ranges over \(F\), we obtain
\[
N(\mathcal A_w)\leq R(w,\delta)
\]
for every word \(w\).

Finally, a \((w,\varepsilon)\)-separated set of maximal
cardinality is \((w,\varepsilon)\)-spanning. Indeed, a point
at \(d_w\)-distance greater than \(\varepsilon\) from every
point of the set could be added while preserving separation.
Therefore
\[
R(w,\varepsilon)\leq B(w,\varepsilon).
\]
The normalized power means preserve each of these inequalities,
including the maximum when \(p=\infty\). Taking logarithms,
dividing by \(n\), and passing to the limit superior as
\(n\to\infty\), followed by the limit as the separation scale
tends to zero or the supremum over finite open covers, gives
\[
h_{\mathrm{sep}}^p(\varphi)
\leq h_{\mathrm{cov}}^p(\varphi)
\leq h_{\mathrm{span}}^p(\varphi)
\leq h_{\mathrm{sep}}^p(\varphi).
\]
\medskip
\noindent\textbf{Proof of Item (7):}
By Item~(6), we may use the separated-set formula for
\(h_{\mathrm{top}}^p(\varphi)\). For every word \(w\) of length
\(n\), the metric \(D_n\) in Bi\'s's definition satisfies
\(d_w\leq D_n\). Thus every \((w,\varepsilon)\)-separated set
is \(\varepsilon\)-separated for \(D_n\), and
\[
M_{p,n}\bigl((B(w,\varepsilon))_{|w|=n}\bigr)
\leq \max_{|w|=n} B(w,\varepsilon)
\leq B_{\mathrm{Bi\acute{s}}}(n,\varepsilon).
\]
Taking logarithms, dividing by \(n\), and passing to the defining
limits gives the two inequalities.
\end{proof}

The uniform separation of
preimages and the contraction of inverse branches for expanding maps give
wordwise estimates for the separated-set counts in terms of
the generator degrees. Taking power means in these estimates
gives the following formula and identifies when the entropy
is independent of \(p\).

\begin{lemma}
\label{nieta}
Let \(\varphi\) be generated by Ruelle-expanding maps
\(\varphi_0,\ldots,\varphi_{m-1}\) on a compact connected
metric space \(X\). Write \(d_i=\deg(\varphi_i)\) for the constant
number of preimages of a point under \(\varphi_i\). Then
\[
h_{\mathrm{top}}^p(\varphi)
=
\begin{cases}
\displaystyle
\frac1p\log\!\left(\frac1m\sum_{i=0}^{m-1}d_i^p\right),
& 0<p<\infty,\\[2ex]
\displaystyle
\log\max_{0\leq i<m}d_i,
& p=\infty.
\end{cases}
\]
In particular, all these entropies coincide with Bufetov's
entropy if and only if the generators have the same degree.
\end{lemma}

\begin{proof}
Each generator is a local homeomorphism. By compactness and
connectedness, it is surjective and has constant finite degree.
For a word \(w=w_0\cdots w_{n-1}\), set
\[
d(w)=\deg(\varphi_w)=\prod_{j=0}^{n-1}d_{w_j}.
\]
Since the family of generators is finite and each generator
is Ruelle-expanding, we may choose \(c>0\) and \(\rho>0\) with
the following properties. Distinct preimages of a point under
any generator have distance greater than \(c\), and every
generator has a contracting inverse branch on the ball of
radius \(\rho\) about any point, through each of its preimages.
Shrink \(\rho\) if necessary so that \(2\rho<c\).

Fix \(0<\varepsilon<c\). We first show that, for every word \(w\),
\[
d(w)\leq B(w,\varepsilon)\leq C_\varepsilon d(w),
\]
where \(C_\varepsilon\) is independent of \(w\).
For the lower bound, take the \(d(w)\) preimages of a point
under \(\varphi_w\). If \(x\) and \(y\) are two distinct
preimages, let \(u\preceq w\) be the longest prefix at which their
images differ, and let \(i\) be the next symbol of \(w\). The two
images under \(\varphi_u\) are distinct preimages of the same point
under \(\varphi_i\), so their distance exceeds \(c\).
The preimages therefore form a \((w,\varepsilon)\)-separated
set.

For the upper bound, choose \(0<\delta<\rho\) with
\(2\delta\leq\varepsilon\), and cover \(X\) by
\(C_\varepsilon\) open balls of radius \(\delta\). For each
such ball, compose inverse branches in reverse time order
along \(w\). At each step, the inverse branch maps the ball
into the ball of radius \(\delta\) around the chosen preimage
of its center. For a single generator, the branches through
the preimages of a center give distinct preimages at every
point of the ball, since the branch images lie in disjoint
balls of radius \(\delta\). They therefore exhaust the
preimages, by constancy of the degree. Iterating this
argument gives \(d(w)\) branch images over each ball that
cover its full preimage under \(\varphi_w\).

At every prefix time, two points in the same branch image
are within \(\delta\) of the corresponding preimage of the
center. Each branch image thus has Bowen diameter at most
\(2\delta\leq\varepsilon\), so it contains at most one point
of a \((w,\varepsilon)\)-separated set. This proves the
upper bound.

For \(0<p<\infty\), summing over all words of length \(n\)
gives
\[
\frac1{m^n}\sum_{|w|=n}d(w)^p
=
\left(\frac1m\sum_{i=0}^{m-1}d_i^p\right)^n.
\]
Consequently,
\[
\left(\frac1m\sum_i d_i^p\right)^{n/p}
\leq M_{p,n}\bigl((B(w,\varepsilon))_{|w|=n}\bigr)
\leq C_\varepsilon\left(\frac1m\sum_i d_i^p\right)^{n/p}.
\]
Taking logarithms,
dividing by \(n\), and passing to the defining limits gives
the formula for finite \(p\).

For \(p=\infty\), the maximum degree among words of length
\(n\) is \((\max_i d_i)^n\), attained by repeating a
generator of largest degree. The same separated-set bounds
give \(h_{\mathrm{top}}^\infty(\varphi)=\log\max_i d_i\).

Finally, if all degrees are equal, every power mean has
that common value. If the degrees differ, the arithmetic
mean is strictly smaller than the maximum, so
\(h_{\mathrm{top}}^1(\varphi)<h_{\mathrm{top}}^\infty(\varphi)\).
\end{proof}

\section{Proof of the theorems}
\label{sec3}

\begin{proof}[Proof of Theorem~\ref{abuela}]
By definition, \(h_{\mathrm{sep}}^1(\varphi)
=h_{\mathrm{Buf}}(\varphi)\). If this value is finite,
Lemma~\ref{pelus}, applied to the exponents \(p\) and \(1\)
in increasing order, gives
\[
\bigl|h_{\mathrm{sep}}^p(\varphi)-h_{\mathrm{Buf}}(\varphi)\bigr|
\leq \left|\frac1p-1\right|\log m.
\]
The right-hand side tends to zero as \(p\to1\). If
\(h_{\mathrm{Buf}}(\varphi)=\infty\), the same lemma forces
\(h_{\mathrm{sep}}^p(\varphi)=\infty\) for every \(p>0\).
Thus in either case,
\[
\lim_{p\to1}h_{\mathrm{sep}}^p(\varphi)
=h_{\mathrm{Buf}}(\varphi).
\]
Substituting the definition of \(h_{\mathrm{sep}}^p\) yields
the stated formula.
\end{proof}

\begin{proof}[Proof of Theorem~\ref{flauta}]
Fix \(0<p\leq\infty\) and \(\varepsilon>0\). Apply
Lemma~\ref{castratus} to the family
\((B(w,\varepsilon))_{w\in F_m^+}\). Its rescaled family
at rate \(s\) is precisely \(a_\varphi^{(p)}(s,\varepsilon)\).
Thus the lemma gives
\[
h_\varepsilon^p(\varphi)
=
\inf\bigl\{s\in\mathbb R:
a_\varphi^{(p)}(s,\varepsilon)\in\ell^p(F_m^+)\bigr\},
\]
where \(h_\varepsilon^p(\varphi)\) is the exponential growth
rate of the normalized power means of the separated-set
counts at scale \(\varepsilon\).

Since these counts are nondecreasing as \(\varepsilon\)
decreases, the supremum of \(h_\varepsilon^p(\varphi)\) over
all positive scales equals its limit as
\(\varepsilon\downarrow0\). Taking the supremum in the
displayed identity therefore gives
\[
h_{\mathrm{top}}^p(\varphi)
=
\sup_{\varepsilon>0}h_\varepsilon^p(\varphi)
=
\Gamma_p\bigl(a_\varphi^{(p)}\bigr).
\]
\end{proof}

\begin{proof}[Proof of Theorem~\ref{thm:weighted-shift}]
Fix \(\varepsilon>0\) and \(1\leq p\leq\infty\). Write
\(D(w)=D_\varepsilon(w)\) and \(T=T_{\varepsilon,p}\).
We first show that for all nonempty words \(v,w\),
\begin{equation}\label{eq:partition-concatenation}
D(v)\leq D(vw)\leq D(v)D(w).
\end{equation}
Every prefix of \(v\) is a prefix of \(vw\), so \(d_v\leq d_{vw}\).
This gives the first inequality. For the second, take partitions
\(\mathcal P_v\) and \(\mathcal P_w\) with \(D(v)\) and \(D(w)\)
parts of diameter at most \(\varepsilon\) for \(d_v\) and \(d_w\),
respectively. The nonempty sets
\[
P\cap\varphi_v^{-1}(Q),
\qquad P\in\mathcal P_v,\quad Q\in\mathcal P_w,
\]
form a partition of \(X\). Each of these sets has
\(d_{vw}\)-diameter at most \(\varepsilon\), since
\[
d_{vw}(x,y)
=
\max\!\left\{
d_v(x,y),\,
d_w\bigl(\varphi_v(x),\varphi_v(y)\bigr)
\right\}.
\]
This proves \eqref{eq:partition-concatenation}.

The weights telescope as symbols are prepended. Thus, for
\(|v|=n\) and \(w\in F_m^+\),
\[
(T^n a)_{vw}
=
m^{-n/p}\frac{D(vw)}{D(w)}\,a_w,
\]
and \(T^n a\) vanishes on words of length at most \(n\).
Set
\[
A_p(n,\varepsilon)
=
M_{p,n}\bigl((D(v))_{|v|=n}\bigr).
\]
For \(1\leq p<\infty\), the unique decomposition of every word
of length greater than \(n\) into a prefix \(v\) of length \(n\)
and a nonempty suffix \(w\) gives
\[
\begin{aligned}
\|T^n a\|_{\ell^p}^p
&=
\sum_{w\in F_m^+}|a_w|^p
\frac{1}{m^n}\sum_{|v|=n}
\left(\frac{D(vw)}{D(w)}\right)^p\\
&\leq A_p(n,\varepsilon)^p\|a\|_{\ell^p}^p,
\end{aligned}
\]
where the inequality follows from
\eqref{eq:partition-concatenation}. For \(p=\infty\), taking
suprema gives \(\|T^n a\|_{\ell^\infty}\leq
A_\infty(n,\varepsilon)\|a\|_{\ell^\infty}\).
In particular, the case \(n=1\) shows that \(T\) is bounded.

For the lower bound, fix \(w_*\in F_m^+\) and let \(e_{w_*}\)
be the unit vector supported at \(w_*\).
Since \(D(vw_*)\geq D(v)\), the formula for \(T^n e_{w_*}\)
gives
\[
\frac{A_p(n,\varepsilon)}{D(w_*)}
\leq \|T^n e_{w_*}\|_{\ell^p}
\leq \|T^n\|
\leq A_p(n,\varepsilon),
\]
including \(p=\infty\). The factor \(D(w_*)\) is independent of
\(n\). The spectral-radius formula therefore gives
\[
\log r(T_{\varepsilon,p})
=
\lim_{n\to\infty}\frac1n\log A_p(n,\varepsilon).
\]

It remains to compare \(D_\varepsilon(w)\) with the
separated-set counts. A part of \(d_w\)-diameter at most
\(\varepsilon\) contains at most one point of a
\((w,\varepsilon)\)-separated set, so
\(B(w,\varepsilon)\leq D_\varepsilon(w)\).
Conversely, the closed \(d_w\)-balls of radius
\(\varepsilon/2\) centered at a
\((w,\varepsilon/2)\)-separated set of maximal cardinality
cover \(X\). Assigning each point to the first such ball
containing it gives a partition into at most
\(B(w,\varepsilon/2)\) parts of \(d_w\)-diameter at most
\(\varepsilon\). Hence
\[
B(w,\varepsilon)\leq D_\varepsilon(w)
\leq B(w,\varepsilon/2).
\]
Taking normalized power means, logarithms, and the limit
superior as \(n\to\infty\) bounds
\(\log r(T_{\varepsilon,p})\) between the separated-set
growth rates at scales \(\varepsilon\) and
\(\varepsilon/2\). Both converge to
\(h_{\mathrm{top}}^p(\varphi)\) as
\(\varepsilon\to0\). Consequently,
\[
h_{\mathrm{top}}^p(\varphi)
=
\lim_{\varepsilon\to0}\log r(T_{\varepsilon,p}).
\]
\end{proof}

\begin{proof}[Proof of Theorem~\ref{kefir}]
The proof of Lemma \ref{nieta} shows that, for every sufficiently
small \(\varepsilon>0\), there is a constant \(C_\varepsilon\)
independent of \(w\) such that
\[
\deg(\varphi_w)\leq B(w,\varepsilon)
\leq C_\varepsilon\deg(\varphi_w).
\]
Fix such an \(\varepsilon\), small enough also that the fixed
points of every \(\varphi_w\) are \((w,\varepsilon)\)-separated.
The latter property follows from strong expansivity, as in the
proof of Theorem~A of~\cite{CarvalhoRodriguesVarandas2017}.
Writing \(P(w)=\#\operatorname{Fix}(\varphi_w)\), we obtain
\[
P(w)\leq B(w,\varepsilon)
\qquad\text{for every word }w.
\]

For the reverse estimate, use the periodic orbital specification
property from the same proof, with shadowing tolerance
\(\varepsilon/3\). Fix a closing word \(v\) of the required length
\(T\), independent of \(n\) and \(w\). Given a word \(w\) of
length \(n\), let \(E_w\) be a \((w,\varepsilon)\)-separated set
of maximal cardinality. For each \(x\in E_w\), periodic orbital
specification gives a point
\(z_x\in\operatorname{Fix}(\varphi_{wv})\) such that
\[
d_w(x,z_x)<\frac{\varepsilon}{3}.
\]
If \(z_x=z_y\), then the triangle inequality gives
\(d_w(x,y)<2\varepsilon/3\). Thus distinct points of \(E_w\)
give distinct fixed points, and
\[
B(w,\varepsilon)\leq P(wv).
\]

For \(0<p<\infty\), set
\[
S_n=\left(\frac1{m^n}\sum_{|w|=n}B(w,\varepsilon)^p\right)^{1/p},
\qquad
Q_n=\left(\frac1{m^n}\sum_{|w|=n}P(w)^p\right)^{1/p}.
\]
For \(p=\infty\), set \(S_n=\max_{|w|=n}B(w,\varepsilon)\)
and \(Q_n=\max_{|w|=n}P(w)\). The first wordwise estimate gives
\(Q_n\leq S_n\). For finite \(p>0\), the map \(w\mapsto wv\)
is injective on words of length \(n\), so
\[
Q_{n+T}^p
=
\frac1{m^{n+T}}\sum_{|u|=n+T}P(u)^p
\geq
\frac1{m^{n+T}}\sum_{|w|=n}B(w,\varepsilon)^p
=
m^{-T}S_n^p.
\]
For \(p=\infty\), taking maxima gives \(Q_{n+T}\geq S_n\).
Hence, with \(1/\infty=0\),
\[
m^{-T/p}S_n\leq Q_{n+T}\leq S_{n+T}.
\]

We now use the degree estimates from the proof of
Lemma \ref{nieta} to identify the growth rate of \(S_n\)
at the chosen fixed scale. For finite \(p>0\), multiplicativity
of the degree under composition gives
\[
\frac1{m^n}\sum_{|w|=n}\deg(\varphi_w)^p
=
\left(\frac1m\sum_{i=0}^{m-1}d_i^p\right)^n.
\]
Consequently, the degree estimates bound \(S_n\) between
\(\bigl(m^{-1}\sum_i d_i^p\bigr)^{n/p}\) and \(C_\varepsilon\)
times that quantity. For \(p=\infty\), the corresponding bounds
are \((\max_i d_i)^n\) and \(C_\varepsilon(\max_i d_i)^n\).
Taking logarithms and dividing by \(n\), both bounds converge to
the value of \(h_{\mathrm{top}}^p(\varphi)\) given by
Lemma \ref{nieta}. Thus
\[
\lim_{n\to\infty}\frac1n\log S_n
=
h_{\mathrm{top}}^p(\varphi).
\]
Taking logarithms in the bounds for \(Q_{n+T}\), dividing by
\(n+T\), and letting \(n\to\infty\) proves the periodic-point
formula.

Finally, for finite \(p>0\), the operator \(\mathcal L_p\) is
positive and satisfies
\[
\mathcal L_p\mathbf 1
=
\left(\frac1m\sum_{i=0}^{m-1}d_i^p\right)\mathbf 1.
\]
By positivity, its operator norm on \(C(X)\) with the supremum
norm is \(\|\mathcal L_p\mathbf 1\|_\infty\). Since this number
is also an eigenvalue, it equals \(r(\mathcal L_p)\).
The degree formula in Lemma \ref{nieta} therefore yields
\[
h_{\mathrm{top}}^p(\varphi)
=
\frac1p\log\!\left(\frac1m\sum_{i=0}^{m-1}d_i^p\right)
=
\frac1p\log r(\mathcal L_p).
\]
\end{proof}

\begin{proof}[Proof of Theorem \ref{madre}]
Fix \(\varepsilon>0\), and choose a finite open cover
\(A_1,\ldots,A_K\) of \(X\) whose members have diameter at most
\(\varepsilon\). Fix \(0<\alpha<1/2\) and choose \(\eta>0\)
such that \((3\eta/\varepsilon)^r<\alpha\).
Let \(\delta>0\) and \(N\) be given by \(\ell^r\)-mean equicontinuity, and cover \(X\) by \(C\) open
balls of radius \(\delta\).

Fix a word \(w\) of length \(n\geq N\). For a point \(x\) in
one of the balls with center \(z\), let
\[
J(x)=\left\{u\preceq w:
d\bigl(\varphi_u(x),\varphi_u(z)\bigr)
>\frac{\varepsilon}{3}\right\}.
\]
Since \(d_{w,r}(x,z)<\eta\), we have
\[
\frac{\#J(x)}{n+1}
\leq \left(\frac{3d_{w,r}(x,z)}{\varepsilon}\right)^r
<\alpha.
\]

Within each ball, record \(J(x)\) and, for every \(u\in J(x)\),
the least index \(i\) for which \(\varphi_u(x)\in A_i\).
If two points in the same ball have the same record, their
images at each recorded time lie in the same \(A_i\), so their
distance is at most \(\varepsilon\). At each remaining time,
their images are both within \(\varepsilon/3\) of the image of
the center, so their distance is at most \(2\varepsilon/3\).
Their Bowen distance is therefore at most \(\varepsilon\).

Consequently, a \((w,\varepsilon)\)-separated set contains at
most one point per record in each ball. Counting the possible
records gives
\[
B(w,\varepsilon)
\leq
C\sum_{j=0}^{\lfloor\alpha(n+1)\rfloor}
\binom{n+1}{j}K^j
\leq
C\exp\!\left((n+1)\bigl[H(\alpha)+\alpha\log K\bigr]\right),
\]
where \(H(\alpha)=-\alpha\log\alpha-(1-\alpha)\log(1-\alpha)\).
For the last inequality, bound \(K^j\) by \(K^{\alpha(n+1)}\)
and apply the binomial theorem with
\(t=\alpha/(1-\alpha)\) to obtain
\[
\sum_{j=0}^{\lfloor\alpha(n+1)\rfloor}\binom{n+1}{j}
\leq t^{-\alpha(n+1)}(1+t)^{n+1}
=\exp\!\bigl((n+1)H(\alpha)\bigr).
\]

The bound holds for every word of length \(n\), so it also
bounds every normalized power mean of the separated-set counts,
including the maximum for \(p=\infty\). Thus
\[
0\leq
\limsup_{n\to\infty}\frac1n
\log M_{p,n}\bigl((B(w,\varepsilon))_{|w|=n}\bigr)
\leq H(\alpha)+\alpha\log K.
\]
The cover used to define \(K\) depends only on \(\varepsilon\).
Letting \(\alpha\to0\) gives zero growth at every fixed
\(\varepsilon\). Finally, letting \(\varepsilon\to0\)
gives \(h_{\mathrm{sep}}^p(\varphi)=0\), which is equivalent
to \(h_{\mathrm{top}}^p(\varphi)=0\) by Item (6) of Lemma~\ref{arroz}.
\end{proof}

\begin{proof}[Proof of Theorem~\ref{thm:lp-variational}]
We use \(\eta\) for an invariant measure on the base shift
and \(\nu\) for a probability measure on \(X\).

Fix a finite open cover \(\mathcal A\), and recall that
\(C_{\mathcal A}(w)=N(\mathcal A_w)\). For
\(\omega\in\Sigma_m^+\), put
\[
\Phi_n(\omega)
=
\log C_{\mathcal A}(\omega_0\cdots\omega_{n-1}).
\]
Each \(\Phi_n\) is continuous because it is constant on cylinders
of length \(n\). The concatenation inequality
\[
C_{\mathcal A}(vw)\leq C_{\mathcal A}(v)C_{\mathcal A}(w)
\]
gives
\[
\Phi_{n+k}(\omega)
\leq \Phi_n(\omega)+\Phi_k(\sigma^n\omega).
\]
Thus, for each \(\eta\in\mathcal M_\sigma(\Sigma_m^+)\),
invariance and subadditivity give the limit
\[
\chi_{\mathcal A}(\eta)
=
\lim_{n\to\infty}\frac1n\int\Phi_n\,d\eta.
\]
Set \(\chi(\eta)=\sup_{\mathcal A}\chi_{\mathcal A}(\eta)\),
where the supremum ranges over finite open covers of \(X\).

Equip \(\Sigma_m^+\) with the metric
\[
d_\Sigma(\omega,\omega')=
\begin{cases}
2^{-\min\{j\geq0:\omega_j\ne\omega'_j\}},
 & \omega\ne\omega',\\
0, & \omega=\omega'.
\end{cases}
\]
For \(0<\delta<1\), let \(Z_n(\delta)\) be the supremum of
\[
\sum_{\omega\in E}\exp\bigl(p\Phi_n(\omega)\bigr)
\]
over all \((n,\delta)\)-separated sets \(E\) for \(\sigma\).
Here separation is measured by the maximum of
\(d_\Sigma(\sigma^j\omega,\sigma^j\omega')\) over \(0\leq j<n\).
Since \(\Phi_n\) is constant on each cylinder \([w]\) of
length \(n\), every point in \([w]\) contributes the same
weight \(C_{\mathcal A}(w)^p\).

For the lower bound, choose one point from each cylinder
of length \(n\). Any two chosen points differ at some
coordinate \(j<n\). After \(j\) shifts, their distance is
\(1>\delta\). The chosen points therefore form an
\((n,\delta)\)-separated set, and
\[
\sum_{|w|=n}C_{\mathcal A}(w)^p\leq Z_n(\delta).
\]

For the upper bound, choose \(L\geq1\) with \(2^{-L}\leq\delta\).
If two points agree on their first \(n+L\) symbols, then
after any \(0\leq j<n\) shifts they still agree on at least
their first \(L\) symbols. Their distance at each of those
times is at most \(\delta\). Thus an \((n,\delta)\)-separated
set contains at most one point in each cylinder of length
\(n+L\). Since each cylinder of length \(n\) contains exactly
\(m^L\) such cylinders, we obtain
\[
Z_n(\delta)\leq m^L\sum_{|w|=n}C_{\mathcal A}(w)^p.
\]
After taking logarithms and dividing by \(n\), the two
bounds differ by at most \(L\log m/n\), which tends to zero
for each fixed \(\delta\).

Finally, write \(S_n=\sum_{|w|=n}C_{\mathcal A}(w)^p\).
Every word of length \(n+k\) decomposes uniquely as \(vw\)
with \(|v|=n\) and \(|w|=k\). The concatenation inequality
gives
\[
S_{n+k}
\leq
\sum_{\substack{|v|=n\\|w|=k}}
C_{\mathcal A}(v)^pC_{\mathcal A}(w)^p
=S_nS_k.
\]
Hence \(\log S_n\) is subadditive, and Fekete's lemma imply that
\(\lim_{n\to\infty}n^{-1}\log S_n\) exists.
The bounds on \(Z_n(\delta)\) identify this limit with the
growth rate of the separated-set sums at every
\(0<\delta<1\). Letting \(\delta\to0\) in the
definition of pressure therefore gives
\[
P_\sigma((p\Phi_n)_n)
=
\lim_{n\to\infty}\frac1n
\log\!\left(\sum_{|w|=n}C_{\mathcal A}(w)^p\right).
\]

By the subadditive variational principle of Cao et al \cite{CaoFengHuang2008},
\[
P_\sigma((p\Phi_n)_n)
=
\sup_{\eta\in\mathcal M_\sigma(\Sigma_m^+)}
\left\{h_\eta(\sigma)+p\,\chi_{\mathcal A}(\eta)\right\}.
\]
Subtracting \(\log m\) and dividing by \(p\) gives the growth
rate of the normalized power means of the counts
\(C_{\mathcal A}(w)\). Taking the supremum over covers and
interchanging the two suprema, we obtain
\begin{equation}\label{eq:lp-base-variational}
h_{\mathrm{top}}^p(\varphi)
=
\sup_{\eta\in\mathcal M_\sigma(\Sigma_m^+)}
\left\{\chi(\eta)+\frac{h_\eta(\sigma)-\log m}{p}\right\}.
\end{equation}

We now identify \(\chi(\eta)\) with the integral of the
topological entropy of the fibers of \(\pi\). Choose a
refining sequence \((\mathcal A_j)_j\) of finite open covers
of \(X\) with mesh tending to zero. By the Lebesgue number
lemma, every finite open cover is refined by some
\(\mathcal A_j\). The subadditive ergodic theorem gives, for
\(\eta\)-almost every \(\omega\), the simultaneous existence
of the limits
\[
\ell_j(\omega)
=
\lim_{n\to\infty}\frac1n
\log C_{\mathcal A_j}(\omega_0\cdots\omega_{n-1}),
\qquad
\int\ell_j\,d\eta=\chi_{\mathcal A_j}(\eta).
\]
The functions \(\ell_j\) are nondecreasing in \(j\) by refinement.

On the fiber \(\pi^{-1}(\omega)\), equipped with the restriction
of the maximum product metric, the Bowen distance through time
\(n\) is the wordwise Bowen distance for
\(\omega_0\cdots\omega_{n-1}\). In the separated-set definition
of fiber entropy, this is the Bowen metric for \(n+1\) iterates,
and dividing by \(n\) or \(n+1\) gives the same growth rate.
The wordwise comparisons between open-cover counts and
separated-set counts from Section~\ref{sec2} therefore give
\[
\sup_j\ell_j(\omega)
=
h_{\mathrm{top}}\bigl(F,\pi^{-1}(\omega)\bigr)
\]
for \(\eta\)-almost every \(\omega\). By cofinality and
monotone convergence,
\[
\chi(\eta)
=
\sup_j\int\ell_j\,d\eta
=
\int_{\Sigma_m^+}
h_{\mathrm{top}}\bigl(F,\pi^{-1}(\omega)\bigr)\,d\eta(\omega).
\]
The relative variational principle of Ledrappier and
Walters~\cite{LedrappierWalters1977} now gives
\[
\chi(\eta)
=
\sup_{\substack{\mu\in\mathcal M_F\\ \pi_*\mu=\eta}}
h_\mu(F\mid\pi).
\]

Substitute this identity into \eqref{eq:lp-base-variational}.
Then group the \(F\)-invariant measures by their \(X\)-marginal
\(\nu=(\pi_X)_*\mu\). For \(0<p<\infty\), this yields
\[
\begin{aligned}
h_{\mathrm{top}}^p(\varphi)
&=
\sup_{\substack{\nu\in\mathcal P(X)\\
                 \mathcal L(\nu)\ne\varnothing}}
\sup_{\mu\in\mathcal L(\nu)}
\left\{
h_\mu(F\mid\pi)
-\frac{\log m-h_{\pi_*\mu}(\sigma)}{p}
\right\}\\
&=
\sup_{\substack{\nu\in\mathcal P(X)\\
                 \mathcal L(\nu)\ne\varnothing}}
h_\nu^p(\varphi).
\end{aligned}
\]

Finally, for every \(\mu\in\mathcal M_F\),
\[
0\leq \log m-h_{\pi_*\mu}(\sigma)\leq\log m.
\]
Taking the supremum over the lifts of each admissible \(\nu\)
therefore gives
\[
h_\nu^p(\varphi)
\leq h_\nu^\infty(\varphi)
\leq h_\nu^p(\varphi)+\frac{\log m}{p}.
\]
Taking the supremum over admissible \(\nu\) and using the
finite-\(p\) formula, we obtain
\[
h_{\mathrm{top}}^p(\varphi)
\leq
\sup_{\substack{\nu\in\mathcal P(X)\\
                 \mathcal L(\nu)\ne\varnothing}}
h_\nu^\infty(\varphi)
\leq h_{\mathrm{top}}^p(\varphi)+\frac{\log m}{p}.
\]
If \(h_{\mathrm{top}}^\infty(\varphi)<\infty\), letting
\(p\to\infty\) and using the exponent comparison proves the
endpoint formula. If \(h_{\mathrm{top}}^\infty(\varphi)=\infty\),
the exponent comparison forces \(h_{\mathrm{top}}^p(\varphi)=\infty\)
for every finite \(p>0\), and the lower bound gives the same
conclusion.
\end{proof}

\begin{proof}[Proof of Theorem~\ref{star}]
Fix \(k\geq1\), and let \(\varphi^{(k)}\) be the diagonal action
on \(X^k\), with associated skew product \(F_k\). Let \(\pi\)
and \(\pi_{X^k}\) denote the projections onto \(\Sigma_m^+\)
and \(X^k\), respectively, and write \(\mathcal M_{F_k}\)
for the set of \(F_k\)-invariant Borel probability measures
on \(\Sigma_m^+\times X^k\).

For each \(\mu\in\mathcal M_{F_k}\), the expression defining
the metric entropy at \(p=1\) reduces to
\[
h_\mu(F_k\mid\pi)
-\bigl(\log m-h_{\pi_*\mu}(\sigma)\bigr)
=
h_\mu(F_k)-\log m.
\]
Since the invariant lift classes, indexed by the marginals
\(\nu=(\pi_{X^k})_*\mu\), together exhaust \(\mathcal M_{F_k}\),
Theorem~\ref{thm:lp-variational} and the classical variational
principle \cite[Theorem~8.6]{Walters1982} give
\[
h_{\mathrm{top}}^1(\varphi^{(k)})
=
\sup_{\mu\in\mathcal M_{F_k}}
\bigl(h_\mu(F_k)-\log m\bigr)
=
h_{\mathrm{top}}(F_k)-\log m.
\]

On the other hand, the diagonal-power identity in
Item~(5) of Lemma~\ref{arroz} gives
\[
h_{\mathrm{top}}^1(\varphi^{(k)})
=
k\,h_{\mathrm{top}}^k(\varphi).
\]
Combining the two identities yields
\[
h_{\mathrm{top}}(F_k)=\log m+k\,h_{\mathrm{top}}^k(\varphi).
\]

Finally, Lemma~\ref{pelus} with exponents \(k\) and \(\infty\)
gives
\[
h_{\mathrm{top}}^k(\varphi)
\leq h_{\mathrm{top}}^\infty(\varphi)
\leq h_{\mathrm{top}}^k(\varphi)+\frac{\log m}{k}.
\]
If \(h_{\mathrm{top}}^\infty(\varphi)\) is finite, these
bounds give convergence to it as \(k\to\infty\). If it is
infinite, the upper bound forces \(h_{\mathrm{top}}^k(\varphi)\)
to be infinite for every \(k\). In either case, the formula
just proved gives
\[
\lim_{k\to\infty}
\frac{h_{\mathrm{top}}(F_k)-\log m}{k}
=
h_{\mathrm{top}}^\infty(\varphi),
\]
which proves \eqref{palus}.
\end{proof}

\section{Examples}
\label{sec4}

\noindent
The examples illustrate the gap between the maximal wordwise
entropy and Bi\'s's entropy, compute the entropy for several
actions, and show how changing the exponent can distinguish
actions with equal Bufetov entropy.

The coordinate shifts show that the upper bound in
Item (7) of Lemma~\ref{arroz} can be strict.

\begin{example}
Let \(X_2=\{0,1\}^{\mathbb N_0}\), let \(S\) be the left shift,
and let \(\psi\) be the action on \(X_2\times X_2\) generated by
\(S\times\mathrm{id}\) and \(\mathrm{id}\times S\). Then
\[
h_{\mathrm{top}}^\infty(\psi)=\log 2
<2\log 2=h_{\mathrm{Bi\acute{s}}}(\psi).
\]
\end{example}

\begin{proof}
Equip \(X_2\) with the metric
\[
d(x,y)=\sum_{j=0}^{\infty}2^{-j-1}|x_j-y_j|,
\]
and use the maximum metric on \(X_2\times X_2\).
Fix \(0<\varepsilon<1/2\), and choose \(L\geq1\) such that
\(2^{-L}\leq\varepsilon\).

If a word \(w\) of length \(n\) shifts the first coordinate
\(k\) times, it shifts the second coordinate \(n-k\) times.
Every intermediate shift iterate in either coordinate occurs
along some prefix of \(w\). Choosing one point for each pair
of initial blocks of lengths \(k+1\) and \(n-k+1\) gives a
\((w,\varepsilon)\)-separated set. Conversely, agreement on
initial blocks of lengths \(k+L\) and \(n-k+L\) gives Bowen
distance at most \(\varepsilon\). Thus
\[
2^{n+2}\leq B(w,\varepsilon)\leq 2^{n+2L}.
\]
Taking the maximum over words of length \(n\) gives
\(h_{\mathrm{sep}}^\infty(\psi)=\log 2\).

For Bi\'s's metric, words of length at most \(n\) include
the powers of either generator up to \(n\). Hence, writing
\(d_n(x,y)=\max_{0\leq j\leq n}d(S^j x,S^j y)\), we have
\[
D_n\bigl((x_1,x_2),(y_1,y_2)\bigr)
=
\max\{d_n(x_1,y_1),d_n(x_2,y_2)\}.
\]
The same block argument now uses lengths \(n+1\) in both
coordinates for the lower bound and \(n+L\) in both coordinates
for the upper bound. It gives
\[
2^{2(n+1)}
\leq B_{\mathrm{Bi\acute{s}}}(n,\varepsilon)
\leq 2^{2(n+L)}.
\]
The resulting exponential growth rate is \(2\log 2\) for
every \(0<\varepsilon<1/2\), so
\(h_{\mathrm{Bi\acute{s}}}(\psi)=2\log 2\).
\end{proof}

The shift and the identity give a direct computation of the
power means by grouping words according to their shift steps.

\begin{example}
\label{stark}
Let \(X=\{0,1\}^{\mathbb N_0}\) be equipped with the metric
\[
d(x,y)=\sum_{j=0}^{\infty}2^{-j-1}|x_j-y_j|.
\]
Let \(\varphi\) be the action of the free semigroup on two generators
on \(X\), with one generator acting by the left shift \(\sigma\)
and the other by the identity. Then
\[
h_{\mathrm{Buf}}(\varphi)=\log\frac{3}{2}.
\]
\end{example}

\begin{proof}
Let \(k(w)\) count the shift symbols in a word \(w\) of length \(n\).
Fix \(0<\varepsilon<1/2\), and choose \(L\) with
\(2^{-L}\leq\varepsilon\). The block argument above, applied in
one coordinate, gives
\[
2^{k(w)+1}\leq B(w,\varepsilon)\leq 2^{k(w)+L}.
\]

For \(0<p<\infty\), the sequence in Theorem~\ref{flauta} satisfies
\[
\sum_{w\in F_2^+}|c_w^{(p)}(s,\varepsilon)|^p
=
\sum_{n\geq1}e^{-spn}\frac1{2^n}
\sum_{|w|=n}B(w,\varepsilon)^p.
\]
By the separated-set bounds, this sum is bounded below and above
by \(2^p\) and \(2^{pL}\) times, respectively, the series
\[
\sum_{n\geq1}e^{-spn}\frac1{2^n}
\sum_{|w|=n}2^{p k(w)}
=
\sum_{n\geq1}
\left[e^{-sp}\frac{1+2^p}{2}\right]^n,
\]
where the equality follows from the binomial theorem. The
geometric series converges precisely when
\[
s>\frac1p\log\!\left(\frac{1+2^p}{2}\right).
\]
This threshold is the same for every \(0<\varepsilon<1/2\).
Since the supremum in Theorem~\ref{flauta} can be taken over
these scales, we obtain
\begin{equation}\label{eq:shift-identity-entropy}
h_{\mathrm{top}}^p(\varphi)
=
\frac1p\log\!\left(\frac{1+2^p}{2}\right),
\qquad 0<p<\infty.
\end{equation}
Taking \(p=1\) gives Bufetov's entropy
\(h_{\mathrm{Buf}}(\varphi)=\log(3/2)\).
\end{proof}

A remark related to this example is as follows. At the critical rate \(s=h_{\mathrm{top}}^p(\varphi)\), the
membership criterion depends on whether \(p\) is finite. For
\(0<p<\infty\), the ratio of the geometric series in the proof
is exactly \(1\). Each word length therefore contributes an
amount bounded below by a positive constant, so
\(c^{(p)}(s,\varepsilon)\notin\ell^p(F_2^+)\).

For \(p=\infty\), the separated-set bounds give
\[
2^{n+1}\leq \max_{|w|=n}B(w,\varepsilon)\leq 2^{n+L}.
\]
Thus the critical rate is \(\log 2\), and at this rate the
rescaled counts satisfy
\[
\max_{|w|=n}
\bigl|c_w^{(\infty)}(\log 2,\varepsilon)\bigr|
=
2^{-n}\max_{|w|=n}B(w,\varepsilon)
\leq 2^L
\]
for every \(n\). Hence
\(c^{(\infty)}(\log 2,\varepsilon)\in\ell^\infty(F_2^+)\).
The infimum in Theorem~\ref{flauta} is therefore attained
at \(p=\infty\) in this example, whereas for finite \(p\)
membership requires a strictly larger rate.

The same action also illustrates the skew-product formula at
integer exponents.

\begin{example}
Let \(\varphi\) be the action on \(X=\{0,1\}^{\mathbb N_0}\)
generated by the identity and the left shift (see Example \ref{stark}). Its diagonal skew
products satisfy \(h_{\mathrm{top}}(F_k)=\log(1+2^k)\) for every
\(k\geq1\), and \(h_{\mathrm{top}}^\infty(\varphi)=\log 2\).
\end{example}

\begin{proof}
By \eqref{eq:shift-identity-entropy} with \(p=k\) and
Theorem~\ref{star},
\[
h_{\mathrm{top}}(F_k)
=\log 2+k\,h_{\mathrm{top}}^k(\varphi)
=\log(1+2^k).
\]
Substitution in \eqref{palus} gives
\(h_{\mathrm{top}}^\infty(\varphi)=\log 2\).
\end{proof}

The degree formula gives a second explicit computation in
which both generators are expanding.

\begin{example}
Let \(X=\mathbb{R}/\mathbb{Z}\), and let \(\varphi\) be the
free semigroup action generated by the doubling and tripling maps
\[
\varphi_0(x)=2x\pmod{1},
\qquad
\varphi_1(x)=3x\pmod{1}.
\]
Then
\[
h_{\mathrm{top}}^p(\varphi)
=
\begin{cases}
\displaystyle \frac1p\log\!\left(\frac{2^p+3^p}{2}\right),
& 0<p<\infty,\\[1ex]
\log 3, & p=\infty.
\end{cases}
\]
In particular, Bufetov's entropy is \(\log(5/2)\), and the
\(\ell^p\)-topological entropies are strictly increasing in \(p\).
\end{example}

\begin{proof}
The generators are Ruelle-expanding, of degrees \(2\) and \(3\).
The formula follows from Theorem~\ref{nieta}. Strict monotonicity
follows from the strict power-mean inequality for \(2\) and \(3\).
At \(p=1\), the formula agrees with
\cite[Example~8.12]{CarvalhoRodriguesVarandas2017}.
\end{proof}

The next pair has the same Bufetov entropy. The other exponents
distinguish the two actions by detecting differences in their
wordwise growth.

\begin{example}
For \(d\geq2\), let \(X_d=\{0,\ldots,d-1\}^{\mathbb N_0}\), and
let \(S_d\) be the left shift on \(X_d\). Let \(\varphi\) be the
action on \(X_3\) generated by \(\mathrm{id}_{X_3}\) and \(S_3\).
Let \(\psi\) be the action on \(X_2\times X_2\) generated by
\(S_2\times\mathrm{id}_{X_2}\) and
\(\mathrm{id}_{X_2}\times S_2\). Then
\[
h_{\mathrm{Buf}}(\varphi)=h_{\mathrm{Buf}}(\psi)=\log 2
\]
but
\[
h_{\mathrm{top}}^p(\varphi)\ne h_{\mathrm{top}}^p(\psi),
\qquad\forall 0<p\leq\infty \mbox{ with } p\ne1.
\]
In particular, the two actions are not topologically conjugate.
\end{example}

\begin{proof}
Replacing binary blocks by ternary blocks in the proof of
Example~\ref{stark} gives
\[
h_{\mathrm{top}}^p(\varphi)
=\frac1p\log\!\left(\frac{1+3^p}{2}\right)
\quad (0<p<\infty),
\qquad
h_{\mathrm{top}}^\infty(\varphi)=\log 3.
\]
The endpoint follows by maximizing the number of shift symbols.
For \(\psi\), the earlier bounds
\(2^{n+2}\leq B(w,\varepsilon)\leq 2^{n+2L}\) apply to every
word of length \(n\). Thus \(h_{\mathrm{top}}^p(\psi)=\log 2\)
for every \(0<p\leq\infty\). At \(p=1\) the two values agree.
Strict monotonicity of the power means of \(1\) and \(3\) gives
different values for every \(p\ne1\). Conjugacy invariance in Item (2) of
Lemma~\ref{arroz} gives the conclusion.
\end{proof}

The preceding example shows that changing \(p\) can distinguish
actions with the same Bufetov entropy. Theorem~\ref{flauta}
interprets these different entropy values as different critical
rates for membership in \(\ell^p(F_m^+)\).
Table~\ref{tab:lp-analogy} summarizes this connection.

\begin{table}[htbp]
\centering
\small
\caption{Sequence-space membership and \(\ell^p\)-topological entropy.}
\label{tab:lp-analogy}
\begin{tabular}{@{}p{0.17\linewidth}@{\hspace{0.025\linewidth}}
                    p{0.34\linewidth}@{\hspace{0.025\linewidth}}
                    p{0.42\linewidth}@{}}
\hline
\textbf{Feature}
& \textbf{Sequence space \(\ell^p\)}
& \textbf{\(\ell^p\)-topological entropy} \\
\hline
Object
& An infinite sequence \(a=(a_j)\).
& An infinite sequence of rescaled counts \(c_w(s,\varepsilon)\)
  indexed by words of all lengths. \\[0.6ex]

Membership
& For finite \(p\), membership means
  \(\sum_j |a_j|^p<\infty\). At \(p=\infty\), it means
  \(\sup_j|a_j|<\infty\).
& At each scale, the entropy is the infimum of the exponential
  rates \(s\) that give membership in \(\ell^p(W^+)\). \\[0.6ex]

Order in \(p\)
& Under counting measure,
  \(\ell^p\subseteq\ell^q\) for \(0<p\leq q\leq\infty\).
& The factor \(m^{-|w|/p}\) changes with \(p\).
  Comparing the normalized power means gives
  \(h_{\mathrm{top}}^p\leq h_{\mathrm{top}}^q\). \\[0.6ex]

Finiteness
& A fixed sequence may belong to one \(\ell^p\) space and fail
  to belong to another.
& By Lemma~\ref{pelus}, a finite entropy at one exponent implies
  finite entropy at every exponent. The critical rates can differ. \\
\hline
\end{tabular}
\end{table}

The last example applies the vanishing result to an
equicontinuous action with dense orbits.

\begin{example}
Let \(X=\mathbb{R}/\mathbb{Z}\) with its usual circle metric,
and fix an irrational number \(\alpha\). Let \(\varphi\) be the
action of the free semigroup on two generators given by
\[
\varphi_0(x)=x+\alpha \pmod{1},
\qquad
\varphi_1(x)=-x \pmod{1}.
\]
Then every orbit is dense in \(X\), and
\[
h_{\mathrm{top}}^p(\varphi)=0
\qquad\text{for every }0<p\leq\infty.
\]
\end{example}

\begin{proof}
The orbit of each point contains its forward orbit under the
irrational rotation, which is dense. Both generators are
isometries for the circle metric, so the word maps form an
equicontinuous family. This implies \(\ell^1\)-mean
equicontinuity, since equicontinuity controls the distance
at every prefix. Theorem~\ref{madre} gives the vanishing.
\end{proof}

\section*{Acknowlengment}

\noindent
C.A.M.  thanks professors R. Metzger and H. Villavicencio for their kindly invitation to visit the Instituto de Matem\'aticas y Ciencias Afines (IMCA) in Lima-Per\'u where part of this manuscript was prepared.

\section*{Funding}

\noindent
M.D. was supported by Science and Technology Department of Jilin province (Grant No. 20260102229JC) and the Education Department of Jilin Province (Grant No. JJKH 20250393KJ).

\section*{Declaration of competing interest}

\noindent
There is no competing interest.

\section*{Data availability}

\noindent
No data was used for the research described in the article.

\end{document}